\documentclass[11pt,a4paper]{amsart}
\usepackage[margin=27mm]{geometry}
\usepackage{amsmath,amssymb,amsthm,mathtools}
\usepackage[T1]{fontenc}
\usepackage{lmodern}
\usepackage[unicode,colorlinks,linkcolor=blue,citecolor=blue,urlcolor=blue]{hyperref}
\numberwithin{equation}{section}
\theoremstyle{plain}
\newtheorem{theorem}{Theorem}[section]
\newtheorem{lemma}[theorem]{Lemma}
\newtheorem{proposition}[theorem]{Proposition}
\newtheorem{corollary}[theorem]{Corollary}
\theoremstyle{definition}
\newtheorem{remark}[theorem]{Remark}
\newtheorem*{ackn}{Acknowledgement}

\newcommand{\C}{\mathbb C}
\newcommand{\D}{\mathbb D}
\newcommand{\Z}{\mathbb Z}
\newcommand{\Q}{\mathbb Q}
\newcommand{\Qt}{\Q/\Z}
\newcommand{\R}{\mathcal R}

\DeclareMathOperator{\diam}{diam}
\DeclareMathOperator{\dist}{dist}

\providecommand{\dimH}{\operatorname{dim}_H}

\title{Renormalizations via puzzle}
\author{Hiroyuki Inou}
\address{Department of Mathematics, Kyoto University}
\email{inou@math.kyoto-u.ac.jp}
\author{Yimin Wang}
\address{Department of Mathematics, Shanghai Normal University}
\email{yiminwang@shnu.edu.cn}

\date{\today}

\begin{document}
\maketitle

\begin{abstract}
In this paper, we show that all the  renormalizable polynomials have non-trivial rational laminations.
In other words, all the renormalizations can be realized via Yoccoz puzzles.
\end{abstract}

\section{Introduction}
Renormalization theory is a central theme  in polynomial dynamics.
Douady-Hubbard \cite{DH} used it to explain the self-similarity of the Mandelbrot set.
Roughly speaking, each  Mandelbrot copy consists of quadratic polynomials with "essentially" the same combinatorics, encoded by a rational lamination.
More precisely, for a polynomial $f$ with connected Julia set, 
its \textit{rational lamination} is a equivalent relation on $\mathbb Q/\mathbb Z$ identifies rational angles whose external rays land at the same point \cite{Kiwi}.
Inou-Kiwi \cite{IK} extended this picture to polynomials of higher degree.
For a post-critically finite hyperbolic polynomial $f_0$ of degree $d\ge 2$ with rational lamination $\lambda_{f_0}$,
they introduced the set of combinatorially renormalizable maps
\[\mathcal C(\lambda_{f_0})=\{f \in \mathcal C_d\mid \lambda_{f} \supset \lambda_{f_0} \}.\]
Recall that a polynomial $f$ with connected Julia set is \textit{renormalizable} if some iterates $f^p$ restricts to a polynomial-like map $f^p\colon U \to V$ with connected  filled Julia set
$K(f^p|_U ) \ne K(f)$.
Inou and Kiwi proved that there is a non-empty subset $\mathcal R(\lambda_{f_0})$ of $\mathcal C(\lambda_{f_0})$ so that all the maps in this set are renormalizable by means of Yoccoz puzzle. 
It is an interesting problem to realize maps in $\mathcal R(\lambda_{f_0})$ by tuning $f_0$ with prescribed internal parameters;
see \cite{IK, IW, SW}.

Conversely, one may ask whether every renormalization can be realized via Yoccoz puzzle.
The aim of this paper is to answer this question affirmatively.

\begin{theorem}\label{thm:main}
Let $f$ be a polynomial of degree $d\geq2$ with connected Julia set.
If $f$ is renormalizable, then the rational lamination $\lambda_{f}$ of $f$ is non-trivial.
\end{theorem}
For unicritical polynomials, a repelling fixed point that disconnects $K(f)$ yields a nontrivial class of periodic angles \cite[Theorems~6.6 and~6.8]{McM}.
Blokh, Oversteegen and Timorin \cite{BOT} treated several special cases for cubic polynomials. 

In this paper, we prove the existence of bi-accessible points in the small filled Julia sets.
\begin{theorem}\label{thm:main'}
Let  $f$ be a polynomial of degree $d\geq2$ with connected Julia set.
Assume that $f$ has a renormalization $f^p\colon U \to V$ with small filled Julia set $K=K(f^p|U)$.

Let $B=\{\theta\in \mathbb Q/\mathbb Z\mid \R_{f}(\theta) ~\mbox{lands on}~K\}$.
For every component $(a,b)$ of $\mathbb R/\mathbb Z\setminus\overline B$, the endpoints $a,b$ are rational and the rays $\R_f(a)$ and $\R_f(b)$ land at the same point of $K$.

In particular, the rational lamination $\lambda_f$ of $f$ is nontrivial.
\end{theorem}

\begin{theorem}\label{thm:landing}
Let $L(K)$ be the set of angles of external rays of $f$ landing on $K$.
Then $L(K)\subseteq\overline B$. In particular, $B$ is dense in $L(K)$.
\end{theorem}

The key idea in the proof of Theorem~\ref{thm:main'} is to associate a
local angle to a global ray without assuming that the ray lands.
This idea already appears in Levin's work on renormalizations~\cite{Levin}
and in the work of Petersen and Zakeri on periodic components of
disconnected filled Julia sets~\cite{PZ}.
%

In Section~2 we show that rays with angles in $\overline B$ approach $K$
uniformly as the potential tends to zero.
In Section~3 we use straightening to construct a semiconjugacy from global
to local angles that identifies the endpoints of each gap of $\overline B$.
In Section~4 we study its fibers and use an area estimate to prove that
these endpoints are rational and their rays land together.

\section{Rational rays}
Let $P$ be a monic centered polynomial of degree $d$ with connected filled Julia set $K(P)$.
Its conformal B\"ottcher coordinate $\Phi_P\colon\C\setminus K(P)\to\C\setminus\overline{\D}$ satisfies
\[\Phi_P(P(z))=(\Phi_P(z))^d.\]
For $\theta\in \mathbb R/\mathbb Z$, the \textit{external ray} of angle $\theta$ for $P$ is defined as
 \[\R_P(\theta)=\{\Phi_P^{-1}(re^{2\pi i \theta})\mid 1<r<\infty\}.\]
For $r>1$, the 
 \textit{equipotential curves} of level $r$ is defined as
  \[E(r)=\{\Phi_P^{-1}(re^{2\pi i \theta})\mid 0\le\theta<1\}.\]
  
We say that $\R_P(\theta)$ \textit{lands} at $x\in K(P)$ if $\lim\limits_{r\to 1}\Phi_P^{-1}(re^{2\pi i\theta})=x$.
  All the external rays of rational angle lands at a (pre-)periodic point \cite[Theorem~18.10]{Mil}.

  Throughout this paper, we fix a renomalizable polynomial $f$ of degree $d\ge 2$ with connected Julia set,
  together with a renormalization $F=f^p\colon U \to V$ whose small filled Julia set is $K=K(f^p|_U)$.
  Put $D=d^p$ and $\delta=\mathrm{deg}(f^p|_U)$.
  
  For $s>0$, write $R_\theta(s)=\Phi_f^{-1}\!\left(e^{s+2\pi i\theta}\right)$.
Then 
\[ F(R_\theta(s))=R_{\sigma_D(\theta)}(Ds),
\]
where $\sigma_D(\theta)=D\theta \mod 1$.
  
  Let $B=\{\theta\in \mathbb Q/\mathbb Z\mid \R_f(\theta)~\mbox{land on}~K\}$.
  \begin{lemma}\label{lem:tail}
For every neighborhood $W$ of $K$, there is $h_W>0$ such that
\begin{equation}\label{eq:tail}
 R_\theta((0,h_W])\subset W\qquad \mbox{for all} ~\theta\in \overline B.
\end{equation}
In particular, every rational angle in $\overline{B}$ belongs to $B$.
\end{lemma}

\begin{proof}
By \cite[Proposition~2.4]{BL} applied to $f^p$, choose $h>0$ such that
\[
 \diam R_\alpha([s,Ds])<\dist(\overline{U},\partial V)
 \qquad(\alpha\in\mathbb R/\mathbb Z,\ 0<s\le h).
\]

Fix $\theta\in B$.
 Its forward orbit $O$ under $\sigma_D$ is finite and contained in $B$, since $\theta$ is rational and $F(K)=K$.
For each $\alpha\in O$, the first exit potential
$s_\alpha=\min\{u>0:R_\alpha(u)\notin U\}$ is positive and finite
because the ray lands on $K$ and tends to infinity as $u\to\infty$.
Choose $\beta\in O$ with $s=s_\beta=\min_{\alpha\in O}s_\alpha$.
Since $s\le s_{\sigma_D(\beta)}$ and $R_\beta(s)\in\partial U$, we have
\[
 R_{\sigma_D(\beta)}(s)\in\overline{U},\qquad
 R_{\sigma_D(\beta)}(Ds)=F(R_\beta(s))\in\partial V.
\]
The diameter bound forces $s>h$. 
Thus $R_\theta((0,h])\subset U$
for every $\theta\in B$. 
By continuity in the angle at each positive
potential, $R_\theta((0,h])\subset\overline{U}$ for every $\theta\in\overline B$.

The compact sets $C_r=\bigcap_{j=0}^r F^{-j}(\overline{U})$ decrease to $K$.
Choose $r$ with $C_r\subset W$.
As $\sigma_D(\overline B)\subset\overline B$, for $\theta\in\overline B$
and $0<u\le hD^{-r}$ we have $F^j(R_\theta(u))=R_{\sigma_D^j(\theta)}(D^ju)
\in\overline{U}$ for $0\le j\le r$.
 Hence \eqref{eq:tail} holds with $h_W=hD^{-r}$.
Every rational ray with angle in $\overline B$ lands, and \eqref{eq:tail} forces its landing point to lie in $K$. 
Thus $\overline B\cap\Qt=B$.
\end{proof}

\begin{lemma}\label{lem:S}
The set $B$ is
 infinite and  and its closure $\overline B$ is nowhere dense in $\mathbb R/\mathbb Z$.
\end{lemma}

\begin{proof}
Repelling periodic points of the polynomial-like map are dense in
$\partial K$ \cite[Section~5.3]{McM}. 
They are repelling periodic points of $F$, hence of $f$.
Every such point is the landing point of a periodic external ray \cite[Theorem~6.8]{McM}. 
Thus $B$ is infinite.

Choose such a point $x$ that is not a critical value of $F$. 
This is possible because there are infinitely many repelling periodic points and only finitely many critical values. 
If $\delta=D$, then $F^{-1}(K)=K$ by counting preimages with multiplicity. Thus $K$ would contain the backward orbit of $x$, hence $J(F)=J(f)$.
Since $K$ is full, this would give $K=K(f)$. Thus $\delta<D$, and exactly $\delta$ of the $D$ preimages of $x$ lie in $K$.
Thus some preimage $z$ lies outside $K$, and it is regular. 
A local inverse branch at $z$ lifts a tail of a periodic ray landing at $x$.
The lifted tail belongs to a global external ray landing at $z$.
 Its angle is rational. 
 If this angle belonged to $\overline B$, Lemma~\ref{lem:tail} would put
the landing point $z$ in $K$, a contradiction. 
Hence $\overline B\ne\mathbb R/\mathbb Z$.

Finally, $\sigma_D(\overline B)\subset \overline B$. 
Any nonempty open interval eventually maps onto $\mathbb R/\mathbb Z$ under $\sigma_D$. 
Thus $\overline B$ cannot contain an interval, since $\overline B$ is not the whole unit circle $\mathbb R/\mathbb Z$.
\end{proof}

\section{A combinatorial model }
Recall that  $f$ is a monic centered polynomial of degree $d\ge 2$ with connected Julia set that is renormalizable.
Its renormalization $f^p\colon U \to V$ is a polynomial-like map of degree $\delta\ge 2$ with small filled Julia set $K$.
The global  map $F=f^p$ is a polynomial of degree $D=d^p$.

By the straightening theorem\cite{DH}, there is a polynomial $Q$ of degree $\delta$
and a quasiconformal map $H\colon \mathbb C\to \mathbb C$ such that 
\[
H(K)=K(Q),\qquad H\circ F=Q\circ H.
\]
near $K$.
 Put $\chi=\Phi_Q\circ H$ on $\C\setminus K$.
Thus $\chi$ is a qc homeomorphism
from $\C\setminus K$ onto $\C\setminus\overline{\D}$.

The main purpose of this section is to prove the following.
\begin{lemma}\label{lem:tau}
There exists a continuous surjection
$\tau\colon \overline B\to\mathbb R/\mathbb Z$ with the following properties.
\begin{itemize}
\item For each $\theta\in\overline B$, $
 \lim\limits_{s\to 0}\chi(R_\theta(s))
 =e^{2\pi i\tau(\theta)}
$.

\item $\tau$ preserves cyclic order on every triple whose three image angles are
distinct and 
\begin{equation}\label{eq:tau-semi}
 \tau(\sigma_D(\theta))=\sigma_\delta(\tau(\theta)),
\end{equation}
for  all $\theta\in \overline B$.

\end{itemize}

\end{lemma}

\begin{proof}
It follows from  Lemma~\ref{lem:tail} that
$|\chi(R_\theta(s))|\to1$ uniformly for $\theta\in\overline B$ as $s\to 0$.

Set $W_\theta(s)=\chi(R_\theta(s))$.
 Choose $s_0>0$ so small that
\begin{equation}\label{eq:local-dynamics}
 \chi(F(R_\theta(s)))=\chi(R_\theta(s))^\delta
\end{equation}
holds for $0<s\leq s_0$. 
On the compact parameter set
$\overline B\times[s_0/D,s_0]$, the curves $W_\theta$ stay away from zero and depend
continuously on $(\theta,s)$. 
Write $W_\theta/|W_\theta|=e^{2\pi i\varphi_\theta}$ with $\varphi_\theta$ continuous on $(0,s_0]$.
Put $I_n=[s_0D^{-n-1},s_0D^{-n}]$ for $n\ge0$.
Uniform continuity gives a common partition of $I_0$ into $N$ intervals
on each of which $W_\theta/|W_\theta|$ lies in some open semicircle.
Thus $\varphi_\theta$ has oscillation at most $N/2$ on $I_0$.
By \eqref{eq:local-dynamics}, $\delta^n\varphi_\theta(s)-\varphi_{\sigma_D^n(\theta)}(D^ns)$
is a constant integer on $I_n$. Thus the oscillation of $\varphi_\theta$ on $I_n$ is at most $N/(2\delta^n)$.
Summing these bounds gives uniform convergence of $W_\theta(s)/|W_\theta(s)|$
as $s\to 0$ to $e^{2\pi i\tau(\theta)}$ for a continuous map $\tau$ on $\overline B$.
Equation~\eqref{eq:tau-semi} follows from
\eqref{eq:local-dynamics}.

For cyclic order, take a global equipotential of $f$ surrounding $K$. Its
image under $\chi$ is a Jordan curve surrounding the unit disk. The portions
of the images of three distinct rays between this curve and their boundary
limits are disjoint crosscuts. Their outer endpoints have the cyclic order
of the global angles, since $\chi$ preserves orientation. Disjoint
crosscuts preserve the cyclic order of their inner endpoints. This proves
the asserted order property.

To prove the surjectivity of $\tau$, we only need to show that  $\tau(B)$ is dense in $\mathbb R/\mathbb Z$.
Fix $\beta\in B$. 
A short tail of $R_\beta$ is carried by $\chi$ to a curve ending at
$e^{2\pi i\tau(\beta)}$. 
Lift this curve under $w\mapsto w^{\delta^n}$ in a thin annulus about the unit circle. 
Its $\delta^n$ lifts end at all $\delta^n$-th roots of that point. 
Choose a neighborhood $U_0\Subset U$ of $K$ where the conjugacy holds.
For fixed $n$, shorten the tail so that the lifts and their first $n$ images under $w\mapsto w^\delta$ lie in an outer collar of the unit circle in $\chi(U_0\setminus K)$.
Under $\chi^{-1}$ the lifts become curves mapped by $F^n$ onto the original ray tail.
They therefore lie in the basin of infinity, where the B\"ottcher coordinate identifies them as ray tails with angles in $\sigma_D^{-n}(\beta)$.
These angles are rational, so the rays land.
Each landing point $y$ satisfies $F^j(y)\in\overline{U_0}\subset U$ for $0\le j<n$ and $F^n(y)\in K$.
Hence $y\in K$ since $F^{-1}(K)\cap U=K$.
 Thus all the indicated local preimage angles belong to $\tau(B)$. 
 The union over $n$ is dense in $\mathbb R/\mathbb Z$. 
 Continuity and compactness then imply $\tau(\overline B)=\mathbb R/\mathbb Z$.
\end{proof}

\begin{remark}\label{remark:L(K)}
Let $L(K)= \{\theta \in \mathbb R/\mathbb Z\mid \R_f(\theta)~\mbox{lands on}~K\}$.
For any $\theta \in L(K)$, the external ray $\R_f(\theta)$ lands at $x\in K$, 
thus $H(\R_f(\theta))$ is a path in $\C\setminus K(Q)$ converging to $H(x)$. 
 Lindel\"of's  theorem \cite[Corollary~6.4]{McM} implies that $\chi(R_\theta(s))$ converges to a
point of the unit circle. 
Denote its angle by $\widetilde\tau(\theta)$.
For $\theta\in L(K)\cap\overline B$, this agrees with $\tau(\theta)$.
The same crosscut argument as above shows that cyclic order is preserved for triples
from $\overline B\cup L(K)$ whenever their three local angles are distinct.
\end{remark}
\begin{lemma}[Monotone extension]\label{lem:monotone}
The map $\tau$ extends uniquely to a continuous monotone
degree-one map $\widehat\tau\colon\mathbb R/\mathbb Z\to\mathbb R/\mathbb Z$.
Moreover, $\widehat\tau$ is constant on the closure of
every component of $\mathbb R/\mathbb Z\setminus\overline B$.
\end{lemma}

\begin{proof}
Choose $a,b\in\overline B$ with $\tau(a)\ne\tau(b)$.
By surjectivity and cyclic-order preservation,
\[
 \tau([a,b]\cap\overline B)=[\tau(a),\tau(b)],
\]
where all arcs are positively oriented.
Moreover, $\tau$ is nondecreasing on $[a,b]\cap\overline B$ with respect to the natural orders on these arcs.
Indeed, this follows by comparing any two points with a third point whose image lies in $(\tau(b),\tau(a))$.

The same holds for the complementary arc $[b,a]$.
Extending $\tau$ constantly over each complementary interval of $\overline B$ therefore gives a nondecreasing surjection on each of the two arcs.
These extensions are continuous by surjectivity and together define a continuous monotone map of degree one.
\end{proof}

\begin{remark}
When the Julia set is disconnected, Petersen and Zakeri \cite{PZ} treat a nondegenerate periodic component of the filled Julia set. 
They construct the analogous monotone semiconjugacy from the angles of external rays accumulating on its boundary to the local angles of the straightened polynomial. 
Moreover, corresponding rays have the same accumulation set, and one lands if and only if the other does.
\end{remark}

\section{Co-accessibility and rationality}
In this section,  we complete the proof of the Main Theorem by proving that the two endpoints of any gap of $\overline B$ are $\lambda_f$-equivalent.

\begin{proposition}\label{prop:coaccess}
If $(a,b)$ is a component of $\mathbb R/\mathbb Z\setminus \overline B$, then
$\tau(a)=\tau(b)$. 
Moreover,
\begin{equation}\label{eq:coaccess}
 \overline{\R_f(a)}\cap\overline{\R_f(b)}\cap\partial K\ne\varnothing.
\end{equation}
\end{proposition}

\begin{proof}
By Lemma~\ref{lem:monotone},  $\tau(a)=\tau(b)$.
Write $\zeta=e^{i2\pi \tau(a)}$.

Let $\psi=\Phi_Q^{-1}$ and define, for small $r>0$,
\[
 C_r=\{w\mid |w-\zeta|=r,\ |w|>1\}.
\]
The Cauchy--Schwarz inequality gives
\[
 \operatorname{length}(\psi(C_r))^2
 \leq 2\pi r\int_{C_r}|\psi'(w)|^2\,|dw|.
\]
Note that the image under $\psi$ of a bounded outer collar of the unit circle has
finite area. Integrating with respect to $dr/r$ shows that
\[
 \int_0^\varepsilon
 \frac{\operatorname{length}(\psi(C_r))^2}{r}\,dr<\infty.
\]
Consequently there is  a sequence $r_j\to 0$ with
$\operatorname{diam}(\psi(C_{r_j}))\to0$.

Both curves $\chi(R_a(s))$ and $\chi(R_b(s))$ tend to $\zeta$ and cross
every sufficiently small $C_{r_j}$. Choose crossing points on both curves.
Their images under $\psi$ have distance tending to zero. 
Uniform continuity of $H^{-1}$ on a compact neighborhood then shows that the
corresponding points on $R_a$ and $R_b$ also have distance tending to zero.
A convergent subsequence gives a common limit point. 
By \eqref{eq:tail}, it belongs to $K$. 
Since both rays lie outside $K$, this point is in $\partial K$, proving \eqref{eq:coaccess}.
\end{proof}

\begin{lemma}\label{lem:injective}
For every $t\in\mathbb R/\mathbb Z$, the restriction of $\sigma_D$ to $\tau^{-1}(t)\cap \overline{B}$ is injective.
\end{lemma}

\begin{proof}
Suppose $x,y\in \overline B$ satisfy $\tau(x)=\tau(y)=t$ and $\sigma_D(x)=\sigma_D(y)$.
For any $\theta\in \mathbb R/\mathbb Z$,  put $W_\theta(s)=\chi(R_\theta(s))$.
Equation~\eqref{eq:local-dynamics} gives
$W_x(s)^\delta=W_y(s)^\delta$ for small $s>0$.
Thus $W_x(s)/W_y(s)$ is a constant $\delta$-th root of unity. 
Since both curves tend to $e^{2\pi it}$, the constant is $1$. Injectivity of $\chi$
then gives $R_x(s)=R_y(s)$ and hence $x=y$.
\end{proof}

\begin{lemma}\label{lem:irr}
If $t$ is irrational, then $\tau^{-1}(t)\cap \overline{B}$ contains at most one point.
\end{lemma}

\begin{proof}
For any $u\in \mathbb R/\mathbb Z$, set $J_u= \widehat\tau^{-1}(u)$.
Note that $J_u$ is  a closed circular interval (that may be a point).
Since $t$ is irrational, the angles $\delta^nt$ are all distinct.
Thus the interiors of the intervals $J_{\delta^nt}$ are disjoint. 
Their lengths tend to zero.

Suppose that there are distinct $x,y\in \overline{B}$ satisfy $\tau(x)=\tau(y)=t$.
By~\eqref{eq:tau-semi},
their $n$-th images lie in $J_{\delta^nt}$.
 Hence
\[
 \ell_n=\operatorname{dist}_{\mathbb R/\mathbb Z}(\sigma_D^n (x),\sigma_D^n (y))\to0.
\]
Lemma~\ref{lem:injective} gives $\sigma_D^n (x)\ne \sigma_D^n (y)$ for all $n\in \mathbb N$.
Therefore, $\ell_n>0$ for all $n\in \mathbb N$.
 For large $n$, $\ell_n<1/(2D)$, and therefore $\ell_{n+1}=D\ell_n$. 
This contradicts $\ell_n\to0$.
\end{proof}

\begin{lemma}\label{lem:rat}
If $t\in\Qt$,  then  every point of $\tau^{-1}(t)\cap \overline{B}$ is rational.
\end{lemma}

\begin{proof}
First suppose $t$ is periodic of period $q$, and set
$X=\tau^{-1}(t)\cap \overline{B}$ and $T=\sigma_D^q$. 
By~\eqref{eq:tau-semi}, $T(X)\subset X$.
It follows from  Lemma~\ref{lem:injective}  that $T|_X$ is
injective.
By \cite[Lemma~18.8]{Mil},  $X$ is finite. 
The injective map $T\colon X\to X$ is then a permutation, 
hence all points of $X$ are periodic and rational.

For a preperiodic $t$, iterate it to a periodic angle. 
The corresponding fiber maps injectively into the finite periodic fiber. 
Thus it also consists of rational angles.
\end{proof}

Now we are in a position to prove the Main Theorem.
\begin{proof}[Proof of Theorem~\ref{thm:main'}]
Fix a  component $(a,b)$ of $\mathbb R/\mathbb Z \setminus \overline{B}$.
It follows from Proposition~\ref{prop:coaccess} that $\tau(a)=\tau(b)$.
Set $t=\tau(a)$. 
Since $a\ne b$, Lemma~\ref{lem:irr} implies that $t$ is rational, and Lemma~\ref{lem:rat} then gives $a,b\in\Qt$. 
Rational
rays land, and Lemma~\ref{lem:tail} places their landing points in $K$.
By~\eqref{eq:coaccess}, their closures intersect at a point of $\partial K$.
Since both rays land, their landing points must be this common point. This
gives a rational ray pair rooted in $\partial K$.
\end{proof}

Theorem~\ref{thm:landing} follows from the next corollary.
\begin{corollary}\label{cor:landing}
We have $\overline{L(K)}=\overline B$ and
\[
 \dimH \overline B=\frac{\log\delta}{\log D}=\frac{\log\delta}{p\log d}<1.
\]
\end{corollary}
\begin{proof}
Suppose that $\theta\in L(K)$ lies in a gap $(a,b)$ of $\overline B$.
By Proposition~\ref{prop:coaccess}, $\tau(a)=\tau(b)=t$.
If $\widetilde\tau(\theta)\ne t$, choose $c\in B$ with
$\tau(c)\notin\{t,\widetilde\tau(\theta)\}$, using the density of $\tau(B)$.
Since $c\notin[a,b]$, the triples $(a,\theta,c)$ and $(b,\theta,c)$
have opposite cyclic orders but the same triple of distinct local angles,
contrary to Remark~\ref{remark:L(K)}. Thus $\widetilde\tau(\theta)=t$.

By Theorem~\ref{thm:main'}, $\R_f(a)$ lands at some $x\in K$ and $a$ is rational.
Let $y$ be the landing point of $\R_f(\theta)$. Applying Lindel\"of's theorem
\cite[Theorem~6.3]{McM} to $\Phi_Q^{-1}$ along the two curves
$\chi(\R_f(a))$ and $\chi(\R_f(\theta))$ shows that $\R_Q(t)$ lands
at both $H(x)$ and $H(y)$. Thus $x=y$. Choose $k\ge0$ with $\sigma_d^k(a)$
periodic. Since a periodic ray lands at $f^k(x)$, every ray landing there
is periodic \cite[Theorem~6.8]{McM}. In particular, $\sigma_d^k(\theta)$
is periodic, so $\theta\in B$, a contradiction.
This proves $B\subseteq L(K)\subseteq\overline B$
and hence $\overline{L(K)}=\overline B$.


Since $F(K)=K$, we have $\sigma_D(B)\subset B$. Thus $\overline B$ is compact
and forward invariant under $\sigma_D$.
 Moreover $\tau\colon \overline B \to\mathbb R/\mathbb Z$ is a factor map from $(\overline B,\sigma_D)$ onto $(\mathbb R/\mathbb Z, \sigma_\delta)$.
 Indeed, it is continuous and surjective by Lemma~\ref{lem:tau}, and it semiconjugates $\sigma_D$ to $\sigma_\delta$. 
Every fiber of $\tau$ is finite by Lemmas~\ref{lem:irr} and~\ref{lem:rat}. 
Hence Bowen's entropy inequality for finite-to-one factors
\cite{Bowen} gives $h_{\mathrm{top}}(\sigma_D|_{\overline B})=h_{\mathrm{top}}(\sigma_\delta)=
\log\delta$.

Furstenberg's formula \cite{Furstenberg} for compact
$\sigma_D$-forward-invariant sets $X\subset\mathbb R/\mathbb Z$ gives
$\dimH X=h_{\mathrm{top}}(\sigma_D|_X)/\log D$.
Taking $X=\overline B$, we obtain
\[
 \dimH \overline{B}=\frac{\log\delta}{\log D}=\frac{\log\delta}{p\log d},
\]
as required.

\end{proof}

\begin{ackn}
 The first author is partially supported by JSPS KAKENHI Grant Number JP18K03367.
The second author was partially supported by NSFC (Grant No. 12501108), and
sponsored by the Natural Science Foundation of Shanghai (Grant No. 25ZR1402412).
While finishing this manuscript, we became aware of the recent preprint \cite{CGZ} of Jie Cao, Yan Gao and Jinsong Zeng, 
who kindly shared with us their alternative approach to this problem. 
We thank them for informing us of their work.

ChatGPT was used to assist with editing the paper and checking the mathematical proofs. 

\end{ackn}

\end{document}